\documentclass[12pt,reqno]{amsproc}%
\usepackage{amsfonts}
\usepackage{amsmath}
\usepackage{amssymb}
\usepackage{color}
\usepackage{graphicx}%
 \theoremstyle{plain}
\newtheorem{theorem}{Theorem}[section]

\newtheorem{definition}[theorem]{Definition}

\newtheorem{lemma}[theorem]{Lemma}

\newtheorem{proposition}[theorem]{Proposition}
\newtheorem{remark}[theorem]{Remark}

\numberwithin{equation}  {section}

\newcommand{\A}{\mathfrak A}
\newcommand{\C}{\mathfrak C}
\newcommand{\BH}{\mathcal B(\mathcal{H})}
\newcommand{\KH}{\mathcal K(\mathcal{H})}
\newcommand{\Calkin}{\mathfrak C}
\newcommand{\Proj}{\mathcal P}
\providecommand{\M}{}
\renewcommand{\M}{\mathcal M}
\newcommand{\sa}{\mathrm{sa}}
\newcommand{\id}{\operatorname{id}}
\newcommand{\Ad}{\operatorname{Ad}}
\newcommand{\Exp}{\operatorname{Exp}}
\newcommand{\Log}{\operatorname{Log}}
\newcommand{\spec}{\operatorname{sp}}
\newcommand{\dd}{\mathrm d}
\newcommand{\ii}{\mathrm i}
\newcommand{\R}{\mathbb R}

\begin{document}

\title{Isometries on Projections of the Calkin Algebra}
\author{Yuze Ren$^1$}
\address{1. School of Mathematical Sciences, Chongqing Normal University, Chongqing, China}

\author{Wenhua Qian$^{1, \dag}$}
\address{ Email: ererenyuze@163.com, whqian86@163.com, wuwm@amss.ac.cn.}

\author{Wenming Wu$^{1}$}
\begin{abstract}
Let $\C$ be the Calkin algebra on a separable infinite-dimensional complex
Hilbert space $\mathcal H$, and let $\Proj(\C)$ denote its set of projections.
We characterize the surjective isometries of $\Proj(\C)$ with respect to the
norm metric. Every such isometry $\phi$ satisfies
$\phi(\{0_{\C},1_{\C}\})=\{0_{\C},1_{\C}\}$ and, on the nontrivial
projections, has either the form $\phi(p)=J(p)$ for all $p$ or the form
$\phi(p)=1_{\C}-J(p)$ for all $p$, where $J$ is a real-linear
$*$-automorphism of $\C$.
\end{abstract}

\thanks{Qian($\dag$: Correspdonding Author) is supported in part by the Natural Science Foundation of Chongqing Science and Technology Commission(CSTB2025NSCQ-GPX1002) and Wu is supported in part by
NSF of China(No. 12571130) and the Natural Science Foundation of Chongqing Science and Technology Commission(Grant No. CSTB2025NSCQ-LZX0058).}


\maketitle
\section{Introduction}
Wigner's theorem \cite{Wi} is a fundamental rigidity result in the mathematical
formulation of quantum mechanics. It states that every surjective transition probability preserving map on the set of
pure states of a complex Hilbert space is implemented by a unitary or anti-unitary operator. In terms of rank-one
orthogonal projections, the identity
\[
  \|P-Q\|^2=1-\operatorname{Tr}(PQ)
\]
gives an equivalent metric formulation: every surjective isometry on the set of
rank-one projections, with respect to the operator norm, has the form
$P\mapsto UPU^*$, where $U$ is a unitary or antiunitary. 

The metric formulation also leads to extensions in which equality of
distances is replaced by a one-sided inequality. Mori and \v{S}emrl
\cite[Theorems~1.3 and~1.4]{Mori Semrl 2025} proved that every surjective nonexpansive or
noncontractive map on  rank-one projections on a complex
Hilbert space of dimension at least two is a Wigner symmetry. Their
results apply in both finite and infinite dimensions and show that,
under surjectivity, either metric inequality already forces the same
unitary or antiunitary implementation.

Another direction concerns Wigner-type theorems for more general
Grassmann spaces. Let $\Proj_n(\mathcal H)$ denote the set of rank-$n$
orthogonal projections on $\mathcal H$, equipped with the operator norm
metric, also called the gap metric. Botelho, Jamison and Moln\'ar
\cite{BJM 2013} characterized its surjective isometries under the assumption
$\dim\mathcal H \geq 4n$. Geh\'er and \v{S}emrl \cite{Geher 2016} removed
this dimension restriction. Their result gives unitary or antiunitary
conjugation, with the additional possibility $P \mapsto U(I-P)U^*$ when
$\dim\mathcal H=2n$.

The remaining infinite-dimensional case was settled by Geh\'er and
\v{S}emrl in \cite{Geher Semrl 2018}. For a separable infinite-dimensional
Hilbert space, they proved that every surjective isometry of
$\Proj_\infty(\mathcal H)$, the set of projections of infinite rank and
infinite corank, has one of the two forms
\[
  P\longmapsto UPU^*,\qquad
  P\longmapsto U(I-P)U^*,
\]
where $U$ is a unitary or anti-unitary in the complex case. They also described
the surjective isometries of the entire projection space of $\BH$. Related developments include isometries between
projection lattices of von Neumann algebras \cite{Mori 2019} and isometries
of idempotents \cite{Qian et al 2024}. It is natural to ask whether
analogous rigidity holds for its distinguished quotient, the Calkin
algebra. Throughout the rest of the paper, $\mathcal H$ is a separable
infinite-dimensional complex Hilbert space, and we write
\[
  \C=\BH/\KH,
  \qquad \pi:\BH\longrightarrow\C
\]
for the Calkin algebra and the quotient map, respectively.
For a unital $C^*$-algebra $\A$ with unit $1_{\A}$, we write
\[
  \Proj(\A)=\{p\in\A:p=p^*=p^2\}.
\]
Our main result gives a complete characterization of the surjective isometries of
$\Proj(\C)$.
\begin{theorem}\label{thm:main}
Let $\phi\colon\Proj(\Calkin)\to\Proj(\Calkin)$ be surjective and suppose that
\[
  \|\phi(p)-\phi(q)\|=\|p-q\|,
  \qquad
   \forall p,q\in\Proj(\Calkin).
\]
Then $\phi(\{0_{\C},1_{\C}\})=\{0_{\C},1_{\C}\}$ and there exists a real-linear
$*$-automorphism $J$ of the Calkin algebra such that
\[
  \phi(p)=J(p)
  \qquad
 \forall p\in\Proj(\Calkin)\setminus\{0_{\C},1_{\C}\},
\]
or
\[
  \phi(p)=1_{\C}-J(p)
  \qquad
   \forall p\in\Proj(\Calkin)\setminus\{0_{\C},1_{\C}\}.
\]
\end{theorem}

The passage from $\BH$ to $\C$ presents a substantive obstacle. Finite-rank
projections vanish in the quotient, and the norm in $\C$ measures distance
modulo compact operators. Consequently, the finite-rank and subspace
methods used for $\BH$ are no longer directly available. Although every
projection in $\C$ lifts to a projection in $\BH$ \cite{Andruchow 2020}, this does not by itself
provide a lift of an isometry of projection spaces. The classification in
$\BH$ therefore does not directly resolve the quotient problem.

We address this difficulty through the intrinsic geometry of projection
spaces. Metric geometry already plays an essential role in
\cite{Geher 2016,Geher Semrl 2018}, where geometric configurations and
the uniqueness or nonuniqueness of metric geodesics recover relations
between projections. Our approach uses the smooth manifold structure and
canonical connection of $\Proj(\A)$. These structures are available for
every unital $C^*$-algebra; the geometry of projection spaces was developed
in \cite{P R 1987,CPR 1990,Phillips 1992,Brown 1993,CPR 1993}, and geodesics
in the Calkin algebra were studied in \cite{Andruchow 2020}. The key step
here is to recover this differential-geometric structure from the norm
metric alone.

We first show, for a unital $C^*$-algebra $\A$, every
surjective isometry on $\Proj(\A)$ is automatically smooth and
preserves the canonical connection. The nontrivial projections form a
connected manifold $\M:=\Proj(\C)\setminus\{0_{\C},1_{\C}\}$. Each tangent space $T_p\M$ is real-linearly isometric
to $\C$ as a real Banach space, which we denote by $\C_\R$.
Through these identifications, the tangent map $\dd\phi_p$ induces a
surjective real-linear isometry of $\C_\R$. The real form of Kadison's
isometry theorem \cite{Chu et al 1993}, together with primeness and the
structure of Jordan homomorphisms \cite{Herstein 1956,Smiley 1957}, allows
us to construct a real-linear $*$-automorphism $J$. The induced map
$F(p)=J(p)$ or $F(p)=1_{\C}-J(p)$ has the same value and differential as
$\phi$ at a chosen base point. Both maps preserve the canonical
connection, so uniqueness for connection-preserving maps on a connected
manifold gives $F=\phi$ throughout $\M$. This recovers the original
isometry from its action at a single point and on the corresponding
tangent space.

The paper is organized as follows. Section~\ref{sec:geometry} develops the
differential geometry needed for projection spaces and proves the smoothness
and connection-preservation results for general unital $C^*$-algebras.
Section~\ref{sec:calkin-structure} specializes the argument to the Calkin
algebra, constructs the implementing automorphism, and proves the main
theorem.

\section{Preliminary results}\label{sec:geometry}

Throughout this section, $\A$ is a unital $C^*$-algebra. We prove that every
surjective isometry of $\Proj(\A)$ is a
smooth diffeomorphism (Theorem~\ref{thm:regularity}) and preserves the
canonical connection (Theorem~\ref{thm:affine}).

We recall the terminology from \cite[Section~1.3 and Appendix~D]{Schmeding 2022}.
A smooth Banach manifold is a Hausdorff space equipped with an atlas of
charts onto open subsets of Banach spaces, with smooth changes of charts;
the model space may vary between connected components. A map between such
manifolds is smooth when its local coordinate representations are smooth.
A curve is $C^1$ or smooth when its coordinate representations have the
corresponding regularity.

Let $M$ and $N$ be smooth Banach manifolds. For $p\in M$, the tangent space
$T_pM$ consists of equivalence classes of $C^1$ curves through $p$, where
$\gamma_1\sim\gamma_2$ if
\[
  (\chi\circ\gamma_1)'(0)=(\chi\circ\gamma_2)'(0)
\]
in some, and hence every, chart $\chi$ at $p$. We write $\dot\gamma(0)$ for
the corresponding tangent vector. For a smooth map $\Phi:M\to N$, its
tangent map is given by
\[
  \dd\Phi_p\bigl(\dot\gamma(0)\bigr)
  =\left.\frac{\dd}{\dd t}\right|_{t=0}(\Phi\circ\gamma)(t).
\]
Write $\pi_M:TM\to M$ for the tangent-bundle projection. A smooth vector field $X$ is a smooth map $X:M\to TM$ such that $\pi_M\circ X=\mathrm{id}_M$.

The space
$\Proj(\A)$ is a smooth Banach submanifold of $\A_{\sa}$, and its tangent
spaces carry the norm inherited from $\A$; see \cite{P R 1987,CPR 1993}. For piecewise
$C^1$ curves $\gamma$ in $\Proj(\A)$, set
\[
  \ell(\gamma)=\int_0^1\|\dot\gamma(t)\|\,\dd t,\qquad
  d(p,q)=\inf_{\gamma(0)=p,\,\gamma(1)=q}\ell(\gamma).
\]
Let $p\in\Proj(\A)$ and put $p^\perp=1_{\A}-p$. Then
\begin{align*}
  T_p\Proj(\A)
  &=\{x\in\A:x=x^*,\ pxp=p^\perp xp^\perp=0_{\A}\},\\
  N_p\Proj(\A)
  &=\{z\in\A:z^*=-z,\ pzp=p^\perp zp^\perp=0_{\A}\}.
\end{align*}

We introduce $N_p\Proj(\A)$ to facilitate the parametrizations used below; in fact, this space is isometrically isomorphic to
the tangent space $T_p\Proj(\A)$.

\begin{lemma}[\cite{CPR 1993}]\label{lem:theta}
The map
\begin{align}\label{eq:theta}
  \Theta_p\colon N_p\Proj(\A)\longrightarrow T_p\Proj(\A),
  \qquad \Theta_p(z)=[z,p]=zp-pz,
\end{align}
is a real-linear isometric isomorphism, with inverse
$  \Theta_p^{-1}(x)=[x,p]$.

\end{lemma}

The exponential map of $\Proj(\A)$ at $p$
\cite{P R 1987} is written as
\begin{align}\label{eq:exp}
\Exp_p:B_{\pi/2}(0)\subseteq N_p\Proj(\A)\longrightarrow U_p
  &=\bigl\{q\in\Proj(\A):\|p-q\|<1\bigr\},\nonumber\\
\Exp_p(z)&=e^zpe^{-z}.
\end{align}
It is smooth and its inverse is denoted by $\Log_p$.

Define the real-linear map
\begin{align}\label{eq:Pi}
  \Pi_p:\A_{\rm sa}\longrightarrow T_p\Proj(\A),\qquad
  \Pi_p(x)=pxp^\perp+p^\perp xp.
\end{align}
It is readily seen that $\Pi_p^2=\Pi_p$ and
$\operatorname{Ran}\Pi_p=T_p\Proj(\A)$; thus $\Pi_p$ extracts the
codiagonal part of a self-adjoint element.

\begin{definition}[Canonical connection {\cite{P R 1987}}]
Let $X$ and $Y$ be smooth vector fields on $\Proj(\A)$. Choose a
smooth curve $\gamma:(-\varepsilon,\varepsilon)\to\Proj(\A)$ satisfying
$\gamma(0)=p$ and $\dot\gamma(0)=X(p)$, and let
\begin{align}\label{eq:connection}
  (\nabla_XY)(p)
  =
  \Pi_p\left(
  \left.\frac{\dd}{\dd t}Y(\gamma(t))\right|_{t=0}
  \right).
\end{align}
The expression depends only on $\gamma(0)=p$ and
$\dot\gamma(0)=X(p)$, and hence is independent of the chosen curve. This is
the canonical connection on $\Proj(\A)$.
\end{definition}

The following lemma summarizes the local geodesic and distance formulas from \cite{P R 1987,CPR 1993}. We include a short proof for completeness.

\begin{lemma}\label{prop:local-geodesic}
If $z\in N_p\Proj(\A)$ and $\|z\|<\pi/2$, then
\begin{align}\label{eq:geodesic}
  \gamma_z(t)=e^{tz}pe^{-tz}\qquad(0\le t\le1)
\end{align}
is the unique short geodesic joining $p$ and $\Exp_p(z)$, and
\begin{align}\label{eq:distance-sine}
  d\bigl(p,\Exp_p(z)\bigr)=\|z\|,
  \qquad
  \|\Exp_p(z)-p\|=\sin\|z\|.
\end{align}
Consequently, whenever $d(p,q)<\pi/2$,
\begin{align}\label{eq:arcsin}
  \|p-q\|=\sin d(p,q),
  \qquad
  d(p,q)=\arcsin\|p-q\|.
\end{align}
In particular, if $\|p-q\|<1$, then $q=\Exp_p(\Log_p(q))$ and
\begin{align}\label{eq:8.17.1}
  \|\Log_p(q)\|
  =d(p,q)
  =\arcsin\|p-q\|.
\end{align}
\end{lemma}

\begin{proof}
First observe that
\[
  \dot\gamma_z(t)=e^{tz}[z,p]e^{-tz}.
\]
Lemma~\ref{lem:theta} therefore gives
$\|\dot\gamma_z(t)\|=\|[z,p]\|=\|z\|$, and hence
$\ell(\gamma_z)=\|z\|$. The Porta--Recht minimality theorem
\cite{P R 1987} says that, when $\|z\|\leq\pi/2$, this curve minimizes length
among all piecewise smooth curves with the same endpoints. Under the
strict inequality $\|z\|<\pi/2$, injectivity of the exponential chart also
gives uniqueness of the short geodesic. Consequently,
$  d\bigl(p,\Exp_p(z)\bigr)=\|z\|$.

It remains to calculate the ambient norm distance. Put $s_p=2p-1_{\A}$. Since
$z\in N_p\Proj(\A)$, one has $s_pz=-zs_p$, and therefore
\[
  2\bigl(\Exp_p(z)-p\bigr)
  =e^zs_pe^{-z}-s_p=(e^{2z}-1_{\A})s_p.
\]
Write $z=\ii h$, where $h=h^*$ and $\|h\|=\|z\|$. Continuous functional
calculus gives
\begin{align*}
  \|\Exp_p(z)-p\|
  =\frac12\|e^{2\ii h}-1_{\A}\|
  =\max_{\lambda\in\spec(h)}|\sin\lambda|.
\end{align*}
Because $h$ is self-adjoint,
$\|h\|=\max\{|\lambda|:\lambda\in\spec(h)\}$. Since
$\|h\|<\pi/2$, the function $|\sin t|$ is strictly increasing with $|t|$
on $|t|\leq\|h\|$. The last maximum is thus
$\sin\|h\|=\sin\|z\|$.

Finally, if $d(p,q)<\pi/2$, the unique short minimizing geodesic has the form
$t\mapsto\Exp_p(tz)$ with $\|z\|=d(p,q)$; see
\cite{P R 1987,CPR 1993}. Substitution in the norm formula just proved, and
the monotonicity of sine on $[0,\pi/2)$, give \eqref{eq:arcsin} and
\eqref{eq:8.17.1}.
\end{proof}

\begin{remark}
If $p,q\in\mathcal P(\A)$ belong to the same connected component, then
$d(p,q)<+\infty$. If they lie in different connected components, we set
$d(p,q)=+\infty$.
\end{remark}

\begin{proposition}\label{prop1}
Let $\phi:\mathcal P(\A)\to\mathcal P(\A)$ be a bijection. Then
\[
  \|\phi(p)-\phi(q)\|=\|p-q\|
  \qquad  \forall p,q\in\mathcal P(\A),
\]
if and only if
\[
  d(\phi(p),\phi(q))=d(p,q)
  \qquad  \forall p,q\in\mathcal P(\A).
\]
\end{proposition}

\begin{proof}
For $p,q\in\mathcal P(\A)$, define
\[
  D(p,q)=\inf\left\{\sum_{j=1}^{m}\arcsin\|p_j-p_{j-1}\|:
  p_0=p,\ p_m=q,\ \|p_j-p_{j-1}\|<1\right\},
\]
with $D=+\infty$ when no such chain exists. Lemma \ref{prop:local-geodesic}
shows that if $\|p_j-p_{j-1}\|<1$, then
\[
  d(p_{j-1},p_j)=\arcsin\|p_j-p_{j-1}\|,
\]
and that this distance is attained by a short geodesic. Concatenating these
geodesics yields $d(p,q)\leq D(p,q)$.

Conversely, let $\gamma$ be any piecewise $C^1$ curve from $p$ to $q$.
Uniform continuity permits a subdivision
$0=t_0<t_1<\cdots<t_m=1$ such that
$\|\gamma(t_j)-\gamma(t_{j-1})\|<1$ for every $j$. Lemma
\ref{prop:local-geodesic} and the definition of rectifiable distance give
\[
  \arcsin\|\gamma(t_j)-\gamma(t_{j-1})\|
  =d(\gamma(t_{j-1}),\gamma(t_j))
  \leq\ell\bigl(\gamma|_{[t_{j-1},t_j]}\bigr).
\]
Summing and then taking the infimum over $\gamma$ gives $D(p,q)\leq d(p,q)$.
Therefore $D=d$. In particular, $d$ is determined entirely by norm distances
between projections, so every bijective norm isometry preserves $d$.

Conversely, suppose that $\phi$ preserves $d$. When $d(p,q)<\pi/2$,
Lemma~\ref{prop:local-geodesic} gives
$\|p-q\|=\sin d(p,q)$. If $d(p,q)\geq\pi/2$, then necessarily
$\|p-q\|=1$. Hence, in all cases,
\[
  \|p-q\|
  =\sin\left(\min\left\{d(p,q),\frac{\pi}{2}\right\}\right).
\]
Preservation of $d$ now implies preservation of the norm distance.
\end{proof}

\begin{remark}
Let $\phi:\Proj(\A)\to\Proj(\A)$ be a surjective isometry. By
Proposition~\ref{prop1}, $\phi$ preserves the distance $d$. Since
two projections belong to the same connected component exactly when their
$d$-distance is finite, $\phi$ maps connected components bijectively onto
connected components. In particular, if $M$ is a connected component, then
$N=\phi(M)$ is also a connected component.
\end{remark}

\begin{remark}
Every connected component of a Banach manifold is path-connected.
\end{remark}

For each
$p\in\Proj(\A)$, put
\[
  s_p=2p-1_{\A},
\]
and let
\[
  \mathcal S(\A)
  =\{s_p:p\in\Proj(\A)\}
  =\{a\in\A:a=a^*=a^{-1}\}.
\]
For $p\in\Proj(\A)$, define the involution
\begin{align}\label{eq:symmetry}
  \sigma_p(x)=s_pxs_p,
  \qquad x\in\Proj(\A).
\end{align}

In classical Riemannian geometry, $\sigma_p$ is called the geodesic symmetry
at $p$. For projection manifolds, this symmetry was studied by Corach, Porta,
and Recht \cite{CPR 1990,CPR 1993}. Direct computation
gives
\begin{align}\label{eq:central-symmetry}
  \sigma_p(p)=p,
  \qquad
  \dd(\sigma_p)_p=-\id_{T_p\Proj(\A)}.
\end{align}
Moreover, for $z\in N_p\Proj(\A)$, if
$\gamma_z(t)=e^{tz}pe^{-tz}$ is a geodesic through $p$, then
$\sigma_p(\gamma_z(t))=\gamma_z(-t)$. Thus $\sigma_p$ reverses the direction
of every geodesic through $p$.

\begin{lemma}[Local symmetries]\label{lem:local-symmetry}
Let $\phi:\Proj(\A)\to\Proj(\A)$ be a surjective isometry. If
$q,x\in \Proj(\A)$ and $\|x-q\|<\frac{\sqrt3}{4}$, then
\begin{align}\label{eq:symmetry-preserved}
  \phi(\sigma_q(x))=\sigma_{\phi(q)}(\phi(x)).
\end{align}
\end{lemma}

\begin{proof}
Define $\Psi:\mathcal S(\A)\to\mathcal S(\A)$ by
\begin{align}\label{eq:Psi}
  \Psi(s_p):=2\phi(p)-1_{\A}=s_{\phi(p)}.
\end{align}
Put $a=s_x$, $b=s_q$, and
$\delta=\|a-b\|=2\|x-q\|<\sqrt3/2$. Consider
\[
  \mathcal{L}_{a,b}:=\{y\in\mathcal S(\A):
  \|y-a\|=\delta,\ \|y-bab\|=\delta\}.
\]
The element $b$ belongs to $\mathcal{L}_{a,b}$. For $y\in \mathcal{L}_{a,b}$, set
$u=yb$. Conjugation by $b$ interchanges $a$ and $bab$, and hence preserves
$\mathcal{L}_{a,b}$. Since $\|u-1_{\A}\|=\|y-b\|\leq2\delta$ and $u$ is unitary,
$|\lambda+1|\geq2\sqrt{1-\delta^2}$ for $\lambda\in\spec(u)$. Functional
calculus
gives
\begin{align*}
 \|byb-y\|=\|u^2-1_{\A}\|
 \geq 2\sqrt{1-\delta^2}\,\|u-1_{\A}\|
 =2\sqrt{1-\delta^2}\,\|y-b\|.
\end{align*}
The factor on the right is greater than $1$. Applying
\cite[Lemma~2.2]{BJM 2013} to the involution $y\mapsto byb$ shows that every
surjective isometry of $\mathcal{L}_{a,b}$ fixes $b$.

Put
\[
  A_0=\Psi(a),\qquad B_0=\Psi(b),\qquad D_0=\Psi(bab).
\]
$\Psi$ maps $\mathcal{L}_{a,b}$ isometrically onto
\[
  \mathcal{L}_{A_0,D_0}
  :=\{y\in\mathcal S(\A):\|y-A_0\|=\delta,\ \|y-D_0\|=\delta\}.
\]
Set
\[
  S=\frac{A_0+D_0}{2},\qquad R=\frac{A_0-D_0}{2},\qquad
  c=(1_{\A}-R^2)^{-1/2}S.
\]
Here $\|R\|\leq\delta<1$, so $c$ is well defined. The symmetry interpolation
calculation of
\cite[Proposition~3.1]{BJM 2013} gives
$c=c^*=c^{-1}$ and $cA_0c=D_0$, $cD_0c=A_0$. Thus
$\Psi^{-1}\Ad(c)\Psi$ is a surjective isometry of $\mathcal{L}_{a,b}$ and fixes $b$;
equivalently, $c$ commutes with $B_0$. Since $\|S-B_0\|\leq\delta$ and
$\|S\|\leq1$, functional calculus also gives
$\|c-B_0\|
  \leq\frac1{\sqrt{1-\delta^2}}-1+\delta<2$.
Distinct commuting symmetries have distance $2$, so $c=B_0$. Consequently,
\[
  \Psi(bab)=\Psi(b)\Psi(a)\Psi(b).
\]
Since $bab=s_qs_xs_q=s_{\sigma_q(x)}$ and
$\Psi(s_p)=s_{\phi(p)}$, this is precisely \eqref{eq:symmetry-preserved}.
\end{proof}

The geodesic formula in \cite{CPR 1993} gives the midpoint below. We also
prove its local uniqueness, which is essential to the smoothness argument.

\begin{lemma}\label{lem:local-midpoint}
Let $p,q\in \Proj(\A)$ satisfy $\|p-q\|<1$, put $z=\Log_p(q)$, and set
\begin{align}\label{eq:midpoint}
  m_0=\Exp_p(z/2).
\end{align}
Then $\sigma_{m_0}(p)=q$. Moreover, if $m\in\Proj(\A)$ also satisfies
$\sigma_m(p)=q$ and $\|m-p\|<1/\sqrt2$, then $m=m_0$.
\end{lemma}

\begin{proof}
Since $q=e^zpe^{-z}$ and $s_pz=-zs_p$,
\[
  s_q=e^zs_pe^{-z}=e^{2z}s_p,
  \qquad
  s_{m_0}=e^{z/2}s_pe^{-z/2}=e^zs_p.
\]
Therefore
$s_{m_0}s_ps_{m_0}=(e^zs_p)s_p(e^zs_p)=e^{2z}s_p=s_q$, which proves
$\sigma_{m_0}(p)=q$.

Now suppose that $m$ satisfies the two additional hypotheses. The identity
$s_ms_ps_m=s_q$ implies
\[
  (s_ms_p)^2=s_qs_p=e^{2z}.
\]
Moreover,
\[
  \|s_ms_p-1_{\A}\|=\|(s_m-s_p)s_p\|
  =\|s_m-s_p\|=2\|m-p\|<\sqrt2.
\]
Thus every $\lambda\in\spec(s_ms_p)$ satisfies
$|\lambda-1|<\sqrt2$. Since $s_ms_p$ is unitary, its spectrum lies in the
open right semicircle. Consequently, $s_ms_p$ is the principal square root of
$s_qs_p$. On the other hand, $\|z\|<\pi/2$, so the spectrum of $e^z$ also
lies in the open right semicircle, while $(e^z)^2=e^{2z}=s_qs_p$. Uniqueness
of the principal square root gives $s_ms_p=e^z$. Hence
\[
  s_m=s_ms_ps_p=e^zs_p=s_{m_0},
\]
and therefore $m=m_0$.
\end{proof}

\begin{theorem}[Smoothness]\label{thm:regularity}
Let $\phi:\mathcal P(\A)\to\mathcal P(\A)$ be a surjective isometry. Then
$\phi$ is a smooth diffeomorphism. More precisely, for every
$p\in \Proj(\A)$ there exist a real-linear isometric isomorphism
$  V_p:N_p\Proj(\A)\longrightarrow N_{\phi(p)}\Proj(\A)$
and $\delta_p>0$ such that, whenever $\|z\|<\delta_p$,
\begin{align*}
  \phi(\Exp_p(z))=\Exp_{\phi(p)}(V_pz),\quad
  \dd\phi_p\bigl(\Theta_p(z)\bigr)
  =\Theta_{\phi(p)}(V_pz).
\end{align*}
\end{theorem}

\begin{proof}
Let $p\in \Proj(\A)$, put $p'=\phi(p)$, and choose
$0<\varepsilon<\arcsin(\sqrt3/4)$. On
$B_\varepsilon(0)\subset N_p\Proj(\A)$, define
\[
  F_p=\Log_{p'}\circ\phi\circ\Exp_p.
\]
For every $z\in B_\varepsilon(0)$, Lemma~\ref{prop:local-geodesic} and
the fact that $\phi$ is an isometry give
\begin{align*}
  \|F_p(z)\|
  &=\left\|\Log_{p'}\bigl(\phi(\Exp_p(z))\bigr)\right\|
  =d\bigl(p',\phi(\Exp_p(z))\bigr)\\
  &=\arcsin\left\|\phi(\Exp_p(z))-\phi(p)\right\|
  =\arcsin\|\Exp_p(z)-p\|=\arcsin(\sin\|z\|)\\
  &=\|z\|.
\end{align*}
Thus $F_p(B_\varepsilon(0))\subseteq B_\varepsilon(0)\subset N_{p'}\Proj(\A)$.
Conversely, take $w\in B_\varepsilon(0)\subset N_{p'}\Proj(\A)$. Since
$\phi$ is onto, there is $q\in \Proj(\A)$ with
$\phi(q)=\Exp_{p'}(w)$. Then
\[
  \|q-p\|=\|\Exp_{p'}(w)-p'\|=\sin\|w\|<1.
\]
Hence $z=\Log_p(q)$ is defined and
\[
  \|z\|=\arcsin\|q-p\|=\|w\|<\varepsilon,
\]
so $F_p(z)=w$. Consequently, $F_p$ is a bijection between these two open
balls, and $F_p(0)=0$.

Let $z\in B_\varepsilon(0)$ and put $m_0=\Exp_p(z/2)$. By
Lemma~\ref{lem:local-midpoint},
$\sigma_{m_0}(p)=\Exp_p(z)$. Also,
\[
  \|m_0-p\|=\sin\frac{\|z\|}{2}<\frac{\sqrt3}{4}.
\]
Set $q'=\Exp_{p'}(F_p(z))$. Lemma~\ref{lem:local-symmetry} gives
\[
  \sigma_{\phi(m_0)}(p')
  =\phi(\Exp_p(z))
  =\Exp_{p'}(F_p(z))=q'.
\]
Since
$\|\phi(m_0)-p'\|=\|m_0-p\|<1/\sqrt2$, the uniqueness assertion in
Lemma~\ref{lem:local-midpoint} implies
\[
  \phi(m_0)=\Exp_{p'}\left(\frac12F_p(z)\right).
\]
On the other hand, the definition of $F_p$ gives
\[
  \phi(m_0)=\Exp_{p'}\bigl(F_p(z/2)\bigr).
\]
The injectivity of $\Exp_{p'}$ on $B_{\pi/2}(0)$ therefore yields
\[
  F_p(z/2)=F_p(z)/2.
\]

Apply this midpoint argument repeatedly along the geodesic segment
$\gamma(t)=\Exp_p(tz)$, $0\leq t\leq1$. Induction gives
$F_p(tz)=tF_p(z)$
for every dyadic $t=m/2^n\in[0,1]$. The map $F_p$ is continuous, so density
of the dyadic numbers extends this equality to every $t\in[0,1]$. Moreover,
$\sigma_p(\Exp_p(z))=\Exp_p(-z)$; applying
Lemma~\ref{lem:local-symmetry} at $p$ gives
\[
  F_p(-z)
  =\Log_{p'}\sigma_{p'}\bigl(\Exp_{p'}F_p(z)\bigr)
  =-F_p(z).
\]
It follows that, whenever $tz\in B_\varepsilon(0)$,
\[
  F_p(tz)=tF_p(z),\qquad |t|\le1.
\]

Now take $z,w\in B_\varepsilon(0)$. For sufficiently small $t>0$, the
expansion
$\Exp_p(tz)=p+t[z,p]+O(t^2)$, Lemma~\ref{lem:theta}, the fact that $\phi$ is an isometry, and the homogeneity just proved give
\begin{align*}
  \|z-w\|
  &=\lim_{t\to0^+}\frac1t
    \|\Exp_p(tz)-\Exp_p(tw)\|\\
  &=\lim_{t\to0^+}\frac1t
    \|\phi(\Exp_p(tz))-\phi(\Exp_p(tw))\|\\
  &=\lim_{t\to0^+}\frac1t
    \|\Exp_{p'}(tF_p(z))-\Exp_{p'}(tF_p(w))\|\\
  &=\|F_p(z)-F_p(w)\|.
\end{align*}
Thus $F_p$ is a surjective isometry between the two open balls. By
Mankiewicz's extension theorem \cite{Mankiewicz 1972}, it is the restriction
of an affine isometry. Since $F_p(0)=0$, the translation term vanishes, so
there is a real-linear isometric isomorphism
$V_p:N_p\Proj(\A)\to N_{p'}\Proj(\A)$ such that
\[
  F_p(z)=V_pz,\qquad \|z\|<\varepsilon.
\]
Equivalently,
\[
  \phi(\Exp_p(z))=\Exp_{p'}(V_pz),
  \qquad \|z\|<\varepsilon.
\]

The local formula shows that $\phi$ is smooth at every point.
Differentiating this identity at $z=0$, we obtain the formula for its
differential. Indeed, since
\[
  \dd(\Exp_p)_0(z)=\Theta_p(z),
  \qquad
  \dd(\Exp_{p'})_0(V_pz)=\Theta_{p'}(V_pz),
\]
the chain rule gives
\[
  \dd\phi_p\bigl(\Theta_p(z)\bigr)=\Theta_{p'}(V_pz).
\]

Applying the same argument to $\phi^{-1}$ shows that $\phi^{-1}$ is smooth as well; hence $\phi$ is a smooth diffeomorphism.
\end{proof}

We next recall the pushforward of a vector field and the pullback of a
connection. Let $M$ and $N$ be smooth Banach manifolds, let $X$ and $Y$ be
smooth vector fields on $M$, and let $D$ be a connection on $N$.
For a diffeomorphism $f:M\to N$,
write
\[
  (f_*X)(q)=\dd f_{f^{-1}(q)}X(f^{-1}(q))\qquad q\in N.
\]
The vector field $f_*X$ is the pushforward of $X$ under $f$. Define
\[
((f^*D)_XY)(p)=\dd(f^{-1})_{f(p)}(D_{f_*X}f_*Y)(f(p))\qquad p\in M.
\]
This is the pullback connection $f^*D$. If $g:N\to L$ is another
diffeomorphism and $E$ is a connection on $L$, the definition gives
\begin{align}\label{eq:pullback-composition}
  (g\circ f)^*E=f^*(g^*E)
\end{align}
for composable diffeomorphisms.

Corach, Porta, and Recht \cite{CPR 1990} proved that the canonical connection is invariant
under the conjugation action of the unitary group on $\Proj(\A)$. The geodesic symmetry is the special conjugation
$\sigma_r=\Ad(s_r)$, where $s_r=2r-1_{\A}$, and hence we obtain the following
lemma.

\begin{lemma}[\cite{CPR 1990}]\label{lem:connection-invariance}
Let $p,q\in \Proj(\A)$. For all smooth vector fields $X,Y$ on $\Proj(\A)$,
\begin{align}\label{eq:sigma-connection-invariance}
  \left(
  \nabla_{(\sigma_q)_*X}(\sigma_q)_*Y
  \right)\bigl(\sigma_q(p)\bigr)
  =
  \dd(\sigma_q)_p\bigl((\nabla_XY)(p)\bigr).
\end{align}
Here $(\sigma_q)_*X$ and $(\sigma_q)_*Y$ are the pushforwards of $X$ and $Y$
under $\sigma_q$.
\end{lemma}

\begin{theorem}[Preservation of the connection]\label{thm:affine}
Let $\phi:\Proj(\A)\to\Proj(\A)$ be a surjective isometry. Then for all
smooth vector fields $X,Y$ on $\Proj(\A)$ and every $p\in\Proj(\A)$,
\begin{align}\label{eq:affine}
  \dd\phi_p\bigl((\nabla_XY)(p)\bigr)
  =
  \left(
  \nabla_{\phi_*X}(\phi_*Y)
  \right)(\phi(p)),
\end{align}
where $\nabla$ is the canonical connection on $\Proj(\A)$.
\end{theorem}

\begin{proof}
By Theorem~\ref{thm:regularity}, $\phi$ is a smooth diffeomorphism. Pull back
the canonical connection to define
\begin{align}\label{eq:pullback-connection}
  (\widetilde\nabla_XY)(p)
  =\dd(\phi^{-1})_{\phi(p)}\left(
    \left(\nabla_{\phi_*X}(\phi_*Y)\right)(\phi(p))
    \right).
\end{align}
Thus $\widetilde\nabla=\phi^*\nabla$. It remains to prove that
$\widetilde\nabla=\nabla$.

Let $r\in\Proj(\A)$ and put
\[
  U_r=\left\{p\in\Proj(\A):\|p-r\|<\frac{\sqrt3}{4}\right\}.
\]
Lemma~\ref{lem:local-symmetry} gives
\begin{align}\label{eq:local-conjugacy}
  \phi\circ\sigma_r=\sigma_{\phi(r)}\circ\phi\quad\text{on }\;U_r.
\end{align}
Moreover,
$\sigma_r(p)-r=s_r(p-r)s_r$, so
$\|\sigma_r(p)-r\|=\|p-r\|$ and therefore
$\sigma_r(U_r)=U_r$.

Lemma~\ref{lem:connection-invariance} says
\[
  (\sigma_r)^*\nabla=\nabla,
  \qquad
  (\sigma_{\phi(r)})^*\nabla=\nabla.
\]
Using \eqref{eq:pullback-composition} and the local conjugacy
\eqref{eq:local-conjugacy}, we obtain on $U_r$
\begin{align*}
  (\sigma_r)^*\widetilde\nabla
  =(\sigma_r)^*(\phi^*\nabla)
  =(\phi\circ\sigma_r)^*\nabla
  =(\sigma_{\phi(r)}\circ\phi)^*\nabla
  =\phi^*((\sigma_{\phi(r)})^*\nabla)
  =\phi^*\nabla
  =\widetilde\nabla.
\end{align*}
Thus both $\widetilde\nabla$ and $\nabla$ are invariant under $\sigma_r$ on
$U_r$.

Set
\[
  B(X,Y)=\widetilde\nabla_XY-\nabla_XY.
\]
The difference of two connections is $C^\infty(\Proj(\A),\mathbb R)$-linear in both
variables, so $B$ is a tensor of type $(1,2)$. The two invariance identities
imply that, for $p\in U_r$ and $u,v\in T_p\Proj(\A)$,
\begin{align}\label{eq:B-invariance}
  B_{\sigma_r(p)}\bigl(\dd(\sigma_r)_p(u),\dd(\sigma_r)_p(v)\bigr)
  =\dd(\sigma_r)_p\bigl(B_p(u,v)\bigr).
\end{align}
At $p=r$, formula \eqref{eq:central-symmetry} gives
\[
  B_r(-u,-v)=-B_r(u,v).
\]
On the other hand, bilinearity gives
$B_r(-u,-v)=B_r(u,v)$. Hence $B_r=0$. Since $r\in\Proj(\A)$ was arbitrary,
$B=0$ throughout $\Proj(\A)$, and therefore
$\widetilde\nabla=\nabla$.

Finally, \eqref{eq:pullback-connection} now reads
\[
  \dd(\phi^{-1})_{\phi(p)}\left(
    \left(\nabla_{\phi_*X}(\phi_*Y)\right)(\phi(p))
    \right)
  =(\nabla_XY)(p).
\]
Applying $\dd\phi_p$ to both sides proves \eqref{eq:affine}.
\end{proof}

\section{Proof of the main theorem}\label{sec:calkin-structure}

We now specialize to the Calkin algebra and write
$\M:=\Proj(\Calkin)\setminus\{0_{\C},1_{\C}\}$. This manifold is connected
\cite{Andruchow 2020}. The proof proceeds in three stages. We first
identify its tangent spaces with $\Calkin$ as a real Banach space. We then
use the differential of the given isometry at one point to construct a
real-linear $*$-automorphism with the required value and differential,
allowing for complementation. Finally, preservation of the canonical
connection extends this agreement to all of $\M$.

\begin{lemma}[\cite{Andruchow 2020}]\label{lem:projection-lift}
For every $p\in\Proj(\Calkin)$ there exists $P\in\Proj(\BH)$ such that
$\pi(P)=p$. If $p\in\M$, then both $P$ and $I-P$ have infinite rank.
\end{lemma}

The following result is well-known to experts. We include a proof for completeness.

\begin{lemma}\label{lem:simple-prime}
The Calkin algebra $\Calkin$ is simple and prime.
\end{lemma}

\begin{proof}
The compact operators form the unique nonzero proper closed ideal of $\BH$;
hence $\Calkin$ is simple. Suppose that $a\Calkin b=\{0_{\C}\}$ for nonzero
$a,b\in\Calkin$. The ideals
$  I=\overline{\operatorname{span}(\Calkin a\Calkin)}$,
$  J=\overline{\operatorname{span}(\Calkin b\Calkin)}$
are nonzero, so simplicity gives $I=J=\Calkin$. But
$a\Calkin b=\{0_{\C}\}$ implies
$(\Calkin a\Calkin)(\Calkin b\Calkin)=\{0_{\C}\}$, and taking linear spans
and closures yields
$IJ=\{0_{\C}\}$, a contradiction. Thus $\Calkin$ is prime.
\end{proof}

To apply a linear isometry theorem to the differential of $\phi$, we need
concrete coordinates on the tangent spaces. We obtain them by realizing
each nontrivial projection as a diagonal matrix unit in a copy of
$M_2(\Calkin)$ inside $\Calkin$. The following lemma collects this
construction and the resulting tangent-space identification.

\begin{lemma}\label{lem:Lambda-isometry}
For every $p\in\M$, there exist $v,w\in\Calkin$ satisfying
\begin{align}\label{eq:Cuntz-pair}
  v^*v=w^*w=1_{\C},\qquad v^*w=0_{\C},\qquad
  vv^*=p,\qquad ww^*=1_{\C}-p.
\end{align}
For any such pair, the map $\Xi_{v,w}:M_2(\Calkin)\to\Calkin$ given by
\begin{align}\label{eq:matrix-identification}
  \Xi_{v,w}\begin{pmatrix}a_{11}&a_{12}\\a_{21}&a_{22}\end{pmatrix}
  =va_{11}v^*+va_{12}w^*+wa_{21}v^*+wa_{22}w^*
\end{align}
is a complex-linear $*$-isomorphism. Moreover, the map
\begin{align}\label{eq:rectangular-coordinate}
  \Lambda_p:\Calkin_{\R}\longrightarrow T_p\M,
  \qquad \Lambda_p(a)=vaw^*+wa^*v^*,
\end{align}
is a real-linear isometric isomorphism, with inverse
$\Lambda_p^{-1}(x)=v^*xw$. Here $\Calkin_{\R}$ denotes $\Calkin$
regarded as a real Banach space.
\end{lemma}

\begin{proof}
By Lemma~\ref{lem:projection-lift}, there is a projection $P\in\BH$ of
infinite rank and infinite corank such that $\pi(P)=p$. Since
$P\mathcal H$ and $(I-P)\mathcal H$ are both unitarily equivalent to
$\mathcal H$, we may choose isometries $V,W\in\BH$ with ranges
$P\mathcal H$ and $(I-P)\mathcal H$, respectively. Then
\[
  V^*V=W^*W=I,\qquad V^*W=0,\qquad
  VV^*=P,\qquad WW^*=I-P.
\]
Thus $v=\pi(V)$ and $w=\pi(W)$ satisfy \eqref{eq:Cuntz-pair}.
For any pair satisfying these relations, direct computation gives
\[
  \Xi_{v,w}(AB)=\Xi_{v,w}(A)\Xi_{v,w}(B),
  \qquad
  \Xi_{v,w}(A^*)=\Xi_{v,w}(A)^*,
\]
and shows that the inverse map $\Xi_{v,w}^{-1}$ is
\[
  x\longmapsto
  \begin{pmatrix}
    v^*xv&v^*xw\\
    w^*xv&w^*xw
  \end{pmatrix}.
\]
Hence $\Xi_{v,w}$ is a complex-linear $*$-isomorphism. Under this
identification, $p$ corresponds to the first diagonal matrix unit, and
the self-adjoint off-diagonal matrices correspond to $T_p\M$.

In particular, $\Lambda_p$ is a well-defined real-linear map into
$T_p\M$. For $a\in\Calkin$, the relations $v^*w=w^*v=0_{\C}$ give
\[
  \Lambda_p(a)^2=vaa^*v^*+wa^*aw^*,
\]
and the two summands lie in the orthogonal corners $p\Calkin p$ and
$(1_{\C}-p)\Calkin(1_{\C}-p)$. Therefore
\begin{align*}
  \|\Lambda_p(a)\|^2
  =\|\Lambda_p(a)^2\|
  =\max\{\|vaa^*v^*\|,\|wa^*aw^*\|\}
  =\|a\|^2.
\end{align*}
Thus $\Lambda_p$ is a real-linear isometric embedding. If $x\in T_p\M$,
then $x=px(1_{\C}-p)+(1_{\C}-p)xp$ and $x=x^*$, so
\begin{align*}
  \Lambda_p(v^*xw)
  &=vv^*xww^*+ww^*xvv^*\\
  &=px(1_{\C}-p)+(1_{\C}-p)xp=x.
\end{align*}
Hence $\Lambda_p$ is onto, with inverse $x\mapsto v^*xw$.
\end{proof}

Before using these coordinates, observe that every surjective isometry
$\phi$ of $\Proj(\Calkin)$ maps $\M$ onto itself. Indeed, $0_{\C}$ and
$1_{\C}$ are isolated because $\|p\|=\|1_{\C}-p\|=1$ for every $p\in\M$.
For $p\in\M$, choose $v,w$ as in \eqref{eq:Cuntz-pair} and set
$z=wv^*-vw^*$. Then $0_{\C}\ne z\in N_p\Proj(\Calkin)$, and the
distinct projections $\Exp_p(tz)$ converge to $p$ as $t\to0$. Thus
$\{0_{\C},1_{\C}\}$ is exactly the set of isolated points, and $\phi$
permutes this set.

Fix such an isometry $\phi$ and a point $p_0\in\M$, and write
\begin{align}\label{eq:base-differential}
  q_0=\phi(p_0),\qquad
  \dd\phi_{p_0}:T_{p_0}\M\longrightarrow T_{q_0}\M.
\end{align}
By Theorem~\ref{thm:regularity}, $\dd\phi_{p_0}$ is a real-linear
isometric isomorphism.
Using Lemma~\ref{lem:Lambda-isometry}, choose pairs $(v_p,w_p)$ and $(v_q,w_q)$
such that
\begin{align*}
  v_p^*v_p&=w_p^*w_p=1_{\C},&
  v_p^*w_p&=0_{\C},&
  v_pv_p^*&=p_0,&
  w_pw_p^*&=1_{\C}-p_0,\\
  v_q^*v_q&=w_q^*w_q=1_{\C},&
  v_q^*w_q&=0_{\C},&
  v_qv_q^*&=q_0,&
  w_qw_q^*&=1_{\C}-q_0.
\end{align*}

Write
\[
  \Lambda_p:\Calkin_{\R}\longrightarrow T_{p_0}\M,
  \qquad
  \Lambda_q:\Calkin_{\R}\longrightarrow T_{q_0}\M
\]
for the corresponding tangent-space isometries in
\eqref{eq:rectangular-coordinate}, using the subscripts $p$ and $q$ to
distinguish the two chosen pairs.

Lemma~\ref{lem:Lambda-isometry} allows us to express the differential as
an isometry of the real Banach space $\Calkin_{\R}$. Specifically,
\begin{align}\label{eq:transported-L}
  L=\Lambda_q^{-1}\circ\dd\phi_{p_0}\circ\Lambda_p
  \colon\Calkin_{\R}\longrightarrow\Calkin_{\R}
\end{align}
is a surjective real-linear isometry. The next two classical results
describe the algebraic structure of $L$ and provide the ingredients for
the reconstruction below.

\begin{lemma}[{\cite[Theorem~6.4]{Chu et al 1993}}]\label{thm:real-kadison}
Let $A$ and $B$ be unital $C^*$-algebras and let
$T\colon A_{\R}\to B_{\R}$ be a surjective real-linear isometry. Then $T$
preserves the real Jordan triple product
\begin{align}\label{eq:triple-product}
  \{a,b,c\}=\frac12(ab^*c+cb^*a).
\end{align}
In particular, $u=T(1_A)$ is unitary, and
$a\mapsto u^*T(a)$ is a unital real-linear Jordan $*$-isomorphism.
\end{lemma}

\begin{lemma}[\cite{Herstein 1956,Smiley 1957}]\label{thm:smiley}
Let $B$ be a prime ring of characteristic different from $2$ and $3$, and let
$K\colon A\to B$ be a surjective additive Jordan homomorphism; that is,
$K(a^2)=K(a)^2$. Then $K$ is either a ring homomorphism or a ring
antihomomorphism.
\end{lemma}

We can now reconstruct an algebraic map from the value and differential
of $\phi$ at $p_0$.

\begin{proposition}\label{prop:reconstruction}
Let $\phi$ be a surjective isometry of $\Proj(\Calkin)$, and let
$p_0\in\M$. There exists a unital real-linear $*$-automorphism $J$ of
$\Calkin$ such that one of the maps
\[
  F(p)=J(p),\qquad F(p)=1_{\C}-J(p),\qquad p\in\M,
\]
satisfies
\[
  F(p_0)=\phi(p_0),\qquad \dd F_{p_0}=\dd\phi_{p_0}.
\]
\end{proposition}

\begin{proof}
Use the coordinates above for $p_0$ and $q_0=\phi(p_0)$, and let $L$ be
the isometry in \eqref{eq:transported-L}. Apply
Lemma~\ref{thm:real-kadison} to $L$ and put
\begin{align}\label{eq:K}
  u=L(1_{\C}),\qquad K(a)=u^*L(a).
\end{align}
Then $u$ is unitary and $K$ is a unital real-linear Jordan
$*$-isomorphism of $\Calkin$ satisfying
\[
  K(a^*)=K(a)^*,\qquad K(a^2)=K(a)^2.
\]
By Lemmas~\ref{lem:simple-prime} and \ref{thm:smiley}, one of the
following alternatives must hold:
\begin{align}
  K(ab)&=K(a)K(b),
  \tag{I}\label{eq:case-I}\\
  K(ab)&=K(b)K(a).
  \tag{II}\label{eq:case-II}
\end{align}
Let $\Xi_p$ and $\Xi_q$ be the isomorphisms associated with $(v_p,w_p)$ and
$(v_q,w_q)$, respectively, as in \eqref{eq:matrix-identification}, and put
\[
  e_{11}=\begin{pmatrix}1&0\\0&0\end{pmatrix},
  \qquad
  e_{22}=\begin{pmatrix}0&0\\0&1\end{pmatrix},
  \qquad
  X(a)=\begin{pmatrix}0&a\\a^*&0\end{pmatrix}.
\]
Then
\[
  \Xi_p(e_{11})=p_0,
  \qquad
  \Xi_q(e_{22})=1_{\C}-q_0,
\]
and
\[
  \Xi_p(X(a))=\Lambda_p(a),
  \qquad
  \Xi_q(X(a))=\Lambda_q(a).
\]

\smallskip
\noindent\textit{Case \eqref{eq:case-I}: $K$ is multiplicative.}
In this case, we absorb the unitary $u$ into the coordinates at $q_0$.
Set
$\widetilde v_q=v_qu$ and $\widetilde w_q=w_q$. Since $u$ is unitary,
\[
  \widetilde v_q^*\widetilde v_q
  =\widetilde w_q^*\widetilde w_q=1_{\C},
  \qquad
  \widetilde v_q^*\widetilde w_q=0_{\C},
\]
and
\[
  \widetilde v_q\widetilde v_q^*
  +\widetilde w_q\widetilde w_q^*=1_{\C}.
\]
Thus $(\widetilde v_q,\widetilde w_q)$ defines a $*$-isomorphism
\[
  \widetilde\Xi_q:M_2(\Calkin)\longrightarrow\Calkin.
\]
Define
\[
  K^{(2)}:M_2(\Calkin)\longrightarrow M_2(\Calkin),
  \qquad
  K^{(2)}((a_{ij}))=(K(a_{ij})).
\]
The multiplicativity and involution-preserving property of $K$ give
\[
  K^{(2)}(AB)=K^{(2)}(A)K^{(2)}(B),
  \qquad
  K^{(2)}(A^*)=K^{(2)}(A)^*.
\]
Therefore
\begin{align}\label{eq:J-case-I}
  J=\widetilde\Xi_q\circ K^{(2)}\circ\Xi_p^{-1}
\end{align}
is a unital real-linear $*$-automorphism of $\Calkin$. A direct computation
gives $J(p_0)=q_0$ and
\begin{align*}
  J(\Lambda_p(a))
  =v_quK(a)w_q^*+w_qK(a)^*u^*v_q^*
  =\Lambda_q(L(a))
  =\dd\phi_{p_0}(\Lambda_p(a)).
\end{align*}
Since $\Lambda_p$ is surjective,
\begin{align}\label{eq:jet-I}
  J|_{T_{p_0}\M}=\dd\phi_{p_0}.
\end{align}

\smallskip
\noindent\textit{Case \eqref{eq:case-II}: $K$ is antimultiplicative.}
Here we first construct a $*$-antiautomorphism that sends $p_0$ to
$1_{\C}-q_0$ and whose restriction to the tangent space is
$-\dd\phi_{p_0}$. Composing it with the involution will then give the
required $*$-automorphism. Define
\begin{align}\label{eq:tauK}
  \tau_K\begin{pmatrix}a&b\\c&d\end{pmatrix}
  =\begin{pmatrix}K(a)&K(c)\\K(b)&K(d)\end{pmatrix}.
\end{align}
If $A=(a_{ij})$ and $B=(b_{ij})$, then
\[
  \bigl(\tau_K(AB)\bigr)_{ij}
  =\sum_kK(b_{ki})K(a_{jk})
  =\bigl(\tau_K(B)\tau_K(A)\bigr)_{ij}.
\]
Moreover, $\tau_K(A^*)=\tau_K(A)^*$. Thus $\tau_K$ is a unital real-linear
$*$-antiautomorphism. Let
\[
  W_0=\begin{pmatrix}0&1\\1&0\end{pmatrix},
  \qquad
  U_0=\begin{pmatrix}-u&0\\0&1\end{pmatrix},
\]
and define
\begin{align}\label{eq:Gamma}
  \Gamma=\Ad(U_0)\circ\Ad(W_0)\circ\tau_K,
\end{align}
where $\Ad(V)(A)=VAV^*$. Then $\Gamma$ is again a unital real-linear
$*$-antiautomorphism. Furthermore, $\Gamma(e_{11})=e_{22}$ and
\begin{align*}
  \tau_K(X(a))
  =\begin{pmatrix}0&K(a)^*\\K(a)&0\end{pmatrix},\\
  \Ad(W_0)\bigl(\tau_K(X(a))\bigr)
  =X(K(a)),\qquad
  \Gamma(X(a))
  &=-X(uK(a))
  =-X(L(a)).
\end{align*}
Define
\[
  J_0=\Xi_q\circ\Gamma\circ\Xi_p^{-1}.
\]
Then $J_0$ is a unital real-linear $*$-antiautomorphism of $\Calkin$,
$J_0(p_0)=1_{\C}-q_0$, and
\begin{align*}
  J_0(\Lambda_p(a))
  =-\Lambda_q(L(a))
  =-\dd\phi_{p_0}(\Lambda_p(a)).
\end{align*}
By surjectivity of $\Lambda_p$,
\begin{align}\label{eq:J0-jet}
  J_0|_{T_{p_0}\M}=-\dd\phi_{p_0}.
\end{align}
Set
\begin{align}\label{eq:J-case-II}
  J(a)=J_0(a^*).
\end{align}
Since both $J_0$ and the involution reverse multiplication,
\[
  J(ab)
  =J_0(b^*a^*)
  =J_0(a^*)J_0(b^*)
  =J(a)J(b),
\]
and $J(a^*)=J(a)^*$. Hence $J$ is a unital real-linear
$*$-automorphism. Since $p_0$ and every element of $T_{p_0}\M$ are
self-adjoint,
\begin{align}\label{eq:jet-II}
  J(p_0)=1_{\C}-q_0,
  \qquad
  J|_{T_{p_0}\M}=-\dd\phi_{p_0}.
\end{align}

\smallskip
Finally, in case~\eqref{eq:case-I}, define $F(p)=J(p)$; in
case~\eqref{eq:case-II}, define $F(p)=1_{\C}-J(p)$. In both cases $F$ maps $\M$
onto itself and $F(p_0)=q_0$. In case~\eqref{eq:case-I},
\[
  \dd F_{p_0}=\dd J_{p_0}=J|_{T_{p_0}\M}=\dd\phi_{p_0},
\]
whereas in case~\eqref{eq:case-II},
\[
  \dd F_{p_0}=-\dd J_{p_0}=-J|_{T_{p_0}\M}=\dd\phi_{p_0}.
\]
Thus, in either case,
\begin{align}\label{eq:same-jet}
  F(p_0)=\phi(p_0),
  \qquad
  \dd F_{p_0}=\dd\phi_{p_0}.
\end{align}
\end{proof}

The preceding proposition gives agreement at a single point and on its
tangent space. To extend this agreement to all of $\M$, we first verify
that the two algebraic models preserve the canonical connection.

\begin{lemma}\label{lem:standard-affine}
If $J$ is a unital real-linear $*$-automorphism of $\Calkin$, then both maps
\begin{align}\label{eq:standard-models}
  p\longmapsto J(p),
  \qquad
  p\longmapsto1_{\C}-J(p)
\end{align}
are diffeomorphisms of $\M$ that preserve the canonical connection.
\end{lemma}

\begin{proof}
Write
\[
  F_1(p)=J(p),\qquad F_2(p)=1_{\C}-J(p).
\]
Since both $J$ and $J^{-1}$ preserve positive elements, $J$ is an order
isomorphism in both directions on $\Calkin_{\rm sa}$ and therefore preserves
the norm of self-adjoint elements. For every $a\in\Calkin$,
\[
  \|J(a)\|^2
  =\|J(a)^*J(a)\|
  =\|J(a^*a)\|
  =\|a\|^2.
\]
Thus $J$ is a bounded real-linear isometric isomorphism. It maps nontrivial
projections bijectively onto nontrivial projections, so $F_1$ is a smooth
diffeomorphism of $\M$, with
\[
  \dd(F_1)_p(x)=J(x),\qquad x\in T_p\M.
\]

For $p\in\M$ and $a\in\Calkin_{\rm sa}$,
\begin{align}\label{eq:J-Pi}
  J(\Pi_p(a))
  =J(p)J(a)(1_{\C}-J(p))
  +(1_{\C}-J(p))J(a)J(p)
  =\Pi_{J(p)}(J(a)).
\end{align}
Choose a smooth curve $\gamma$ satisfying
$\gamma(0)=p$ and $\dot\gamma(0)=X(p)$, and put
\[
  a_0=
  \left.\frac{\dd}{\dd t}Y(\gamma(t))\right|_{t=0}.
\]
Along the curve $F_1\circ\gamma$,
\[
  \bigl((F_1)_*Y\bigr)(F_1(\gamma(t)))
  =J(Y(\gamma(t))).
\]
Hence, by \eqref{eq:J-Pi} and the definition of the canonical connection,
\begin{align*}
  \left(\nabla_{(F_1)_*X}(F_1)_*Y\right)(F_1(p))
  =\Pi_{J(p)}(J(a_0))
  =J(\Pi_p(a_0))
  =\dd(F_1)_p\bigl((\nabla_XY)(p)\bigr).
\end{align*}
Thus $F_1$ preserves the canonical connection.

Next let $G(p)=1_{\C}-p$. Then
$G^{-1}=G$, $\dd G_p=-\id$, and $\Pi_{1_{\C}-p}=\Pi_p$. Moreover,
\[
  (G_*Y)(G(\gamma(t)))=-Y(\gamma(t)),
\]
so
\[
  \left(\nabla_{G_*X}G_*Y\right)(G(p))
  =-\Pi_p(a_0)
  =\dd G_p\bigl((\nabla_XY)(p)\bigr).
\]
Thus $G$ also preserves the canonical connection. Since
$F_2=G\circ F_1$, the map $F_2$ is likewise a smooth diffeomorphism that
preserves the canonical connection.
\end{proof}

The following result is classical in finite-dimensional differential geometry \cite[Chapter~VI, Proposition~1.1]{Kobayashi 1963} and remains valid for Banach manifolds.

\begin{lemma}[First-jet uniqueness for connection-preserving maps]%
\label{lem:first-jet}
Let $N_1$ and $N_2$ be Banach manifolds equipped with smooth affine
connections, and suppose that $N_1$ is connected. If two
connection-preserving diffeomorphisms $F,G\colon N_1\to N_2$ satisfy
\begin{align}\label{eq:first-jet}
  F(p_0)=G(p_0),
  \qquad
  \dd F_{p_0}=\dd G_{p_0}
\end{align}
at some $p_0\in N_1$, then $F=G$.
\end{lemma}

\begin{proof}
Let $H$ denote either $F$ or $G$. If $\gamma$ is a geodesic in $N_1$, then
connection preservation gives
\[
  \nabla^{N_2}_{(H\circ\gamma)'}(H\circ\gamma)'
  =\dd H_{\gamma(t)}\left(
    \nabla^{N_1}_{\dot\gamma}\dot\gamma
    \right)=0.
\]
Thus $H\circ\gamma$ is a geodesic in $N_2$, with initial velocity
$\dd H_{\gamma(0)}(\dot\gamma(0))$. Uniqueness for the geodesic initial-value
problem implies that, for every $p\in N_1$ and all sufficiently small
$v\in T_pN_1$,
\begin{align}\label{eq:exp-intertwining}
  H\bigl(\Exp^{N_1}_p(v)\bigr)
  =\Exp^{N_2}_{H(p)}\bigl(\dd H_p(v)\bigr).
\end{align}

Define
\[
  E=\{p\in N_1:F(p)=G(p),\ \dd F_p=\dd G_p\}.
\]
By hypothesis, $p_0\in E$, so $E$ is nonempty. Fix $p\in E$. For all
sufficiently small $v\in T_pN_1$, formula \eqref{eq:exp-intertwining} and the
equalities defining $E$ give
\begin{align*}
  F\bigl(\Exp^{N_1}_p(v)\bigr)
  =\Exp^{N_2}_{F(p)}\bigl(\dd F_p(v)\bigr)
  =\Exp^{N_2}_{G(p)}\bigl(\dd G_p(v)\bigr)
  =G\bigl(\Exp^{N_1}_p(v)\bigr).
\end{align*}
If $\gamma_v$ is the geodesic with
$\gamma_v(0)=p$ and $\dot\gamma_v(0)=v$, then
$\Exp^{N_1}_p(sv)=\gamma_v(s)$. Therefore
\[
  \dd(\Exp^{N_1}_p)_0(v)
  =\left.\frac{\dd}{\dd s}\Exp^{N_1}_p(sv)\right|_{s=0}
  =\dot\gamma_v(0)=v.
\]
Thus $\dd(\Exp^{N_1}_p)_0=\id_{T_pN_1}$. By the Banach inverse function
theorem, there is an open neighborhood $W$ of $0$ in $T_pN_1$ such that
$\Exp^{N_1}_p:W\to U$ is a diffeomorphism onto an open neighborhood $U$ of
$p$. Shrinking $W$ if necessary, \eqref{eq:exp-intertwining} holds there.
The preceding calculation then shows $F=G$ on $U$, and hence
$\dd F_x=\dd G_x$ for all $x\in U$. Thus $U\subseteq E$, and $E$ is open.

To see that $E$ is closed, let $p_n\in E$ and $p_n\to p$. Continuity of
$F$ and $G$ gives
\[
  F(p)=\lim_nF(p_n)=\lim_nG(p_n)=G(p)=:q.
\]
Choose local charts
\[
  \alpha:U_0\to\alpha(U_0)\subseteq X_1,
  \qquad
  \beta:V_0\to\beta(V_0)\subseteq X_2
\]
about $p$ and $q$, where $X_1$ and $X_2$ are Banach spaces, and shrink
$U_0$ so that $F(U_0)\cup G(U_0)\subseteq V_0$. Put
\[
  f=\beta\circ F\circ\alpha^{-1},
  \qquad
  g=\beta\circ G\circ\alpha^{-1},
\]
and write $x_n=\alpha(p_n)$ and $x=\alpha(p)$. For large $n$, the chain rule
and $p_n\in E$ give
\[
  f(x_n)=g(x_n),
  \qquad
  \dd f_{x_n}=\dd g_{x_n}.
\]
Since $f$, $g$, and their first derivatives are continuous, passage to the
limit yields
\[
  f(x)=g(x),
  \qquad
  \dd f_x=\dd g_x.
\]
Thus $p\in E$, so $E$ is closed. The connectedness of $N_1$ and the fact that
$E$ is nonempty, open, and closed imply $E=N_1$. Hence $F=G$.
\end{proof}

\begin{proof}[Proof of Theorem~\ref{thm:main}]
As established in the foregoing discussion,
$\phi$ permutes $\{0_{\C},1_{\C}\}$ and maps $\M$ onto itself.

By Theorems~\ref{thm:regularity} and \ref{thm:affine}, the restriction of
$\phi$ to $\M$ is a smooth connection-preserving diffeomorphism. Fix
$p_0\in\M$. Proposition~\ref{prop:reconstruction} gives a real-linear
$*$-automorphism $J$ and a map
$F(p)=J(p)$ or $F(p)=1_{\C}-J(p)$ satisfying
\[
  F(p_0)=\phi(p_0),\qquad \dd F_{p_0}=\dd\phi_{p_0}.
\]
By Lemma~\ref{lem:standard-affine}, $F$ preserves the canonical connection.
Since $\M$ is connected, Lemma~\ref{lem:first-jet} gives $F=\phi$ on $\M$.
Therefore one of the two
alternatives in the theorem holds on every nontrivial projection, while the
first paragraph proves $\phi(\{0_{\C},1_{\C}\})=\{0_{\C},1_{\C}\}$.
\end{proof}

The main theorem may also be written in the unified form
\begin{align}\label{eq:unified-form}
  \phi(p)=\frac{1-\lambda}{2}\,1_{\C}+\lambda J(p)
  \qquad  \forall p\in\M,
\end{align}
for a fixed $\lambda\in\{1,-1\}$.

\begin{proposition}[Uniqueness]%
\label{prop:uniqueness}
The sign $\lambda$ and the real-linear $*$-automorphism $J$ in
\eqref{eq:unified-form} are both unique.
\end{proposition}

\begin{proof}
We first prove uniqueness of $\lambda$. Since
$\mathcal H\cong\mathcal H\oplus\mathcal H\oplus\mathcal H$, there exist
three mutually orthogonal nonzero projections $e_1,e_2,e_3\in\Calkin$ such
that
\[
  e_1+e_2+e_3=1_{\C}.
\]
If the same map satisfies both $\phi(p)=J_1(p)$ and
$\phi(p)=1_{\C}-J_2(p)$, then
\[
  J_1(p)+J_2(p)=1_{\C}
  \qquad  \forall p\in\M.
\]
Taking $p=e_1$ and $p=e_2$, adding the resulting identities, and using the additivity of $J_1$ and $J_2$, we obtain
\[
  J_1(e_1+e_2)+J_2(e_1+e_2)=2\cdot1_{\C}.
\]
But $e_1+e_2\in\M$, so taking $p=e_1+e_2$ gives
\[
  J_1(e_1+e_2)+J_2(e_1+e_2)=1_{\C},
\]
a contradiction. Thus $\lambda$ is unique.

Now fix $\lambda$. If $J_1$ and $J_2$ yield the same representation, then
$J_1(p)=J_2(p)$ for every $p\in\M$. Let
\[
  \alpha=J_2^{-1}\circ J_1.
\]
Then $\alpha$ is a unital real-linear $*$-automorphism that fixes every
projection in $\M$, as well as $0_{\C}$ and $1_{\C}$.

Take $a=a^*\in\Calkin$. Choose a self-adjoint $A\in\BH$ such that
$\pi(A)=a$. By the spectral theorem, there are finite-spectrum self-adjoint
operators $A_n$ with $\|A_n-A\|\to0$. Write
\[
  A_n=\sum_{j=1}^{m_n}\lambda_{j,n}P_{j,n},
\]
where $\lambda_{j,n}\in\mathbb R$ and each $P_{j,n}$ is a projection. Thus
$\pi(A_n)$ is a real-linear combination of projections in $\Calkin$. Since
$\alpha$ fixes all projections and is continuous, $\alpha(a)=a$. Therefore
$\alpha$ fixes every self-adjoint element of $\Calkin$.

Since $\alpha$ preserves the center and
$Z(\Calkin)=\mathbb C\,1_{\C}$, we may write
$\alpha(\ii1_{\C})=\mu1_{\C}$. Multiplicativity and $\alpha(1_{\C})=1_{\C}$ give
\[
  \mu^2 1_{\C}=\alpha((\ii1_{\C})^2)=-1_{\C},
\]
so $\mu=\pm\ii$. Suppose that
\[
  \alpha(\ii1_{\C})=-\ii1_{\C}.
\]
As $\Calkin$ is noncommutative, choose noncommuting self-adjoint elements
$a,b$. Then $c=\ii(ab-ba)$ is a nonzero self-adjoint element, so
$\alpha(c)=c$. On the other hand, since $\alpha$ fixes $a$ and $b$ and is
multiplicative,
\[
  \alpha(c)
  =\alpha(\ii1_{\C})\alpha(ab-ba)
  =-\ii(ab-ba)
  =-c,
\]
a contradiction. Hence $\alpha(\ii1_{\C})=\ii1_{\C}$. It follows that, for every
$x\in\Calkin$,
\[
  \alpha(\ii x)=\alpha(\ii1_{\C})\alpha(x)=\ii\alpha(x),
\]
so $\alpha$ is complex-linear. Every $x\in\Calkin$ can be written as
$x=a+\ii b$ with $a,b$ self-adjoint. Therefore
$\alpha(x)=a+\ii b=x$. Thus $\alpha=\id$, and consequently $J_1=J_2$.
\end{proof}




\end{document}